\documentclass[11pt]{amsart}
\usepackage{amssymb,amsmath,amsthm}
\usepackage{enumitem}
\usepackage{booktabs}
\usepackage[margin=1.1in]{geometry}
\usepackage[hidelinks]{hyperref}

\newtheorem{theorem}{Theorem}[section]
\newtheorem{lemma}[theorem]{Lemma}
\newtheorem{proposition}[theorem]{Proposition}
\newtheorem{corollary}[theorem]{Corollary}
\newtheorem{conjecture}[theorem]{Conjecture}
\theoremstyle{definition}

\newtheorem{example}[theorem]{Example}
\theoremstyle{remark}
\newtheorem{remark}[theorem]{Remark}

\newcommand{\N}{\mathbb{N}}
\newcommand{\Z}{\mathbb{Z}}
\DeclareMathOperator{\lev}{lev}
\DeclareMathOperator{\len}{len}
\DeclareMathOperator{\val}{val}

\title[Eliahou's number at depth four]{Eliahou's number and Wilf's conjecture at depth four:\\ the first level}

\author{Mohammad F. Marashdeh}
\address{Mutah University, Karak, Jordan}
\email{marashdeh@mutah.edu.jo}

\subjclass[2020]{Primary 20M14; Secondary 11B13, 11D07, 05A20}
\keywords{Numerical semigroup, Wilf's conjecture, Eliahou's number, Ap\'ery set, depth, sumset}

\begin{document}

\begin{abstract}
For a numerical semigroup $S$ with multiplicity $m$, conductor $c$ and depth $q=\lceil c/m\rceil$, Eliahou's number $W_0(S)$ is a lower bound for the Wilf number $W(S)=e\,n-c$. It is nonnegative for $q\le3$ but can be negative at depth four. We study depth four when every left primitive element other than $m$ lies in $(m,c-2m)$, the first of Eliahou's levels. Write $A$ for the number of minimal generators in $[c,c+m)$. In the examples of Eliahou and Fromentin with $W_0<0$, the left primitive elements other than $m$ lie in the upper half $[(c-m)/2,\,c-2m)$ of this interval. For all such semigroups we prove $W_0+A\ge x-1$, where $x+1$ is the number of left primitive elements. We then prove an exact identity that writes $W_0$ through the carries of sums of left primitive elements, for first-level profiles in every depth $q\ge3$. It yields $W_0\ge0$ on an interval that is longer than Eliahou's by the factor $(q-1)/(q-2)$, and, at depth four, when at most one left primitive element lies in the upper half, or exactly two under a mild condition. A closed formula for $W_0$ at depth four shows that $W_0<0$ with a left primitive element in the lower half needs at least five left primitive elements, and this bound is attained.
\end{abstract}

\maketitle

\section{Introduction}\label{sec:intro}

A \emph{numerical semigroup} is a submonoid $S$ of $(\N,+)$ with finite complement. Its \emph{multiplicity} $m$ is its least nonzero element, its \emph{conductor} $c$ is the least integer with $c+\N\subseteq S$, and its \emph{embedding dimension} $e$ is the number of its minimal generators. Let $n=|S\cap[0,c)|$. Wilf asked in 1978 \cite{Wil78} whether always
\begin{equation}\label{eq:Wilf}
W(S):=e\,n-c\ \ge\ 0 ,
\end{equation}
that is, whether $S$ contains at least a proportion $1/e$ of the integers in $[0,c)$. The inequality is known for $e\le3$ \cite{FGH87}, for $c\le2m$ \cite{Kap12} and $c\le3m$ \cite{Eli18}, for $e\ge m/2$ \cite{Sam12} and $e\ge m/3$ \cite{Eli20}, for $n\le4$ \cite{DM06} and $n\le12$ \cite{EMA21}. A recent preprint, not yet refereed, announces a proof for $n=13$ \cite{Gas26}. It has been verified for $m\le18$ \cite{BGOW20}, up to genus $60$ \cite{FH16} and $100$ \cite{DEF25}, and for $c\le200$ \cite{Bac26}; see Delgado's survey \cite{Del20}.

Svoray has proved the inequality whenever at most four minimal generators lie below $c$ \cite[Thm.~A(3)]{Svo26}. He also showed that only finitely many numerical semigroups with $4\le e<m$ can violate it \cite[Thm.~A(1)]{Svo26}, each with $c<m^3$ and $(c+m-1)/m<2^{10^{127}}$ \cite[Thm.~B]{Svo26}. Outside this finite set, his Theorem~A(2) also settles the case of equality, a question raised by Moscariello and Sammartano \cite{MS15}. For the equality case see also \cite{Mar26}. There it is shown that $W(S)=0$ with $e\ge\operatorname{t}(S)+1$, where $\operatorname{t}(S)$ is the type of $S$, forces $e=2$ or $S=\langle m,km+1,\dots,km+m-1\rangle$; this completes the description of the case $W(S)=0$ with $c\le2m$ given in \cite{Kap12}. The same paper also writes $W(S)$ as a sum of terms involving the type and the pseudo-Frobenius numbers, and reduces Wilf's conjecture to a conjectural inequality between them; this is a different decomposition from the identity of Lemma~\ref{lem:fl-identity}. Svoray's bound is too large for direct verification, so a new infinite class matters mainly inside his exceptional set. Our results are stated for Eliahou's number $W_0$, which is studied in its own right \cite{EF19,Del18,AMF23,Bac26}; Wilf's inequality follows. The argument of \cite{Svo26} does not appear to use $W_0$, and it does not separate the minimal generators in $[c,c+m)$, which play a central role in Theorem~\ref{thm:intro-uh} below.

Eliahou \cite{Eli18} divides $[0,c)$ into intervals, all but the lowest of length $m$; their number is the \emph{depth} $q=\lceil c/m\rceil$. From the left primitive elements, that is, the minimal generators below $c$, he builds an integer $W_0(S)\le W(S)$. Macaulay's theorem on Hilbert functions gives $W_0\ge0$ for $q\le3$, which settles those depths. At depth four the method no longer applies: Eliahou and Fromentin found semigroups with $W_0<0$ \cite{EF19}. The five of genus at most $60$, and the infinite families of \cite[Prop.~3.3]{EF19}, all have depth four \cite{EF19,Del18}. Bacher \cite{Bac26} has since constructed many further families, including examples of depth five and eight. He lists all semigroups with $W_0<0$ and $c\le200$, and, conditionally on a conjecture, those with $c\le320$.

At depth four write $c=3m+\delta$ with $1\le\delta\le m$, so that $\delta=m-\rho$ in Eliahou's notation $c=4m-\rho$. Eliahou's first level is $[c-3m,c-2m)=[\delta,m+\delta)$. We say that $S$ has \emph{first-level profile} if every left primitive element other than $m$ lies in $(m,m+\delta)$. All five semigroups of genus at most $60$ with $W_0<0$, and the families of \cite[Prop.~3.3]{EF19}, have first-level profile, with all these elements in the upper half $[m+\delta/2,m+\delta)$. Most of Bacher's depth-four examples also have this property, but not all (Example~\ref{ex:lowerneg}). These examples satisfy Wilf's inequality \cite{EF19,Del18}, and the first result explains why.

\begin{theorem}\label{thm:intro-uh}
Let $S$ be a numerical semigroup of depth four. Suppose that $S$ has $x+1\ge2$ left primitive elements, and that all of them other than $m$ lie in $[m+\delta/2,\ m+\delta)$. Then
\[
W_0(S)+A\ \ge\ x-1,
\]
where $A$ is the number of minimal generators of $S$ in $[c,c+m)$. In particular $e\,n-c\ge x-1+A(n-5)\ge0$.
\end{theorem}

This is Theorem~\ref{thm:upperhalf}. On the families of \cite[Prop.~3.3]{EF19}, $W_0=-\binom{x+1}{3}$, so $W_0$ is unbounded below in this range. The minimal generators in $[c,c+m)$ make up the deficit for the following reason. Let $X$ be the set of offsets $a$ of the left primitive elements $m+a\ne m$. Consider a triple sum $(m+a)+(m+b)+(m+b')$ that reaches a point of $[c,c+m)$ not reached by shorter sums. All three of its pair sums $a+b$, $a+b'$, $b+b'$ lie outside $m+(X\cup\{0\})$, and this makes such points scarce. On the other hand, every point of $[c,c+m)$ that is not a sum of left primitive elements is a minimal generator.

Below the midpoint a different obstruction occurs, and it can be analysed in every depth. Suppose that $S$ has first-level profile, with $c=(q-1)m+\delta$. We prove the exact identity
\[
W(S)=\Upsilon-\Omega+A_{\mathrm{hi}}+A\,(n-q),\qquad W_0(S)=\Upsilon-\Omega+A_{\mathrm{hi}},
\]
where $A_{\mathrm{hi}}\le A$ is the number of minimal generators in $[c,qm)$. Here $\Upsilon\ge0$ counts the pairs (left primitive element other than $m$, element of $S$ below $c$) missed by an injection from summands of Ap\'ery elements. The single negative term $\Omega$ counts how often the offsets of sums of left primitive elements pass a multiple of $m$. Zhai \cite{Zha11} and Svoray \cite{Svo26} also use factorizations of Ap\'ery elements and carries of residues; Remark~\ref{rem:carries} compares the approaches. If $\Omega$ is at most the number of unused pairs, then $W_0\ge A_{\mathrm{hi}}\ge0$. Three situations allow this.

\begin{theorem}\label{thm:intro-lower}
Let $S$ be a numerical semigroup of depth $q\ge3$, with $c=(q-1)m+\delta$ and $1\le\delta\le m$.
\begin{enumerate}[label=\textup{(\alph*)}]
\item If every left primitive element of $S$ lies in $[m,\ m+\delta/(q-2))$, then $W_0(S)\ge0$ and $e\,n\ge c$.
\item If $q=4$, every left primitive element of $S$ lies in $[m,m+\delta)$, and at most one of them lies in $[m+\delta/2,\ m+\delta)$, then $W_0(S)\ge0$ and $e\,n\ge c$.
\item Let $q=4$, and suppose that every left primitive element of $S$ lies in $[m,m+\delta)$ and that exactly two of them, $m+\beta_1<m+\beta_2$, lie in $[m+\delta/2,\ m+\delta)$. If $2\beta_2<m$, or if some left primitive element lies in $(m,m+\delta/2)$ and at most nine lie in the interval
\[
\bigl(2m-\beta_1,\ \min\{m+\delta/4,\ 2m+\delta-2\beta_2\}\bigr),
\]
then $W_0(S)\ge0$ and $e\,n\ge c$.
\end{enumerate}
\end{theorem}

Part~(a) is Theorem~\ref{thm:lower}, part~(b) is Theorem~\ref{thm:oneupper}, part~(c) is Theorem~\ref{thm:twoupper}, and Theorem~\ref{thm:nonwrap} is a more general criterion at depth four. In each case the proof gives the sharper bound $W_0(S)\ge A_{\mathrm{hi}}$. For $q\ge4$, Eliahou obtained $W_0\ge\rho$ when the left primitive elements lie in $[m,m+\delta/(q-1)]$ \cite[Thm.~7.1, Cor.~7.2]{Eli18}. Part~(a) enlarges this interval by the factor $(q-1)/(q-2)$, at the cost of the weaker conclusion $W_0\ge A_{\mathrm{hi}}$. Writing a left primitive element as $m+a$, the interval in~(c) is $m+(m-\beta_1,\ \min\{\delta/4,\ m+\delta-2\beta_2\})$, as in Theorem~\ref{thm:twoupper}. It is empty unless $\beta_1>m-\delta/4$ and $2\beta_2<\beta_1+\delta$; the constant nine comes from the proof and is explained after Theorem~\ref{thm:twoupper}. Together with Theorem~\ref{thm:intro-uh}, parts~(b) and~(c) settle the first level at depth four in two situations. One is when the left primitive elements other than $m$ all lie in one half of $(m,m+\delta)$. The other is when exactly two lie in the upper half, apart from configurations with at least ten small lower elements.

In the remaining configurations, $X$ meets both halves of $[1,\delta)$, and some triple sums of elements of $X$ pass $m$ while all their pair sums are at least $\delta$. One may ask whether $W_0<0$ forces every left primitive element other than $m$ into the upper half; Theorem~\ref{thm:intro-uh} would then cover all first-level profiles. Section~\ref{sec:closed} derives a closed formula for $W_0$ and shows that the answer is yes with at most four left primitive elements (Theorem~\ref{thm:fourlpe}) and no with five (Example~\ref{ex:lowerneg}). With five or more left primitive elements, any proof must use the minimal generators in $[c,c+m)$. Section~\ref{sec:problems} states an inequality that would resolve the entire first-level case (Conjecture~\ref{conj:first}) and the general depth-four inequality $W_0+A\ge0$ (Conjecture~\ref{conj:d4}).

The two approaches are complementary. In the upper half the sumsets of $X$ are rigid enough to be counted directly, and the generators in $[c,c+m)$ appear as the gaps they leave. Below the midpoint this rigidity is lost, but sums of small offsets rarely pass a multiple of $m$, and the identity measures exactly how rare these carries must be. Section~\ref{sec:prelim} recalls $W_0$ and its relation to $W$. Section~\ref{sec:d4semi} proves Theorem~\ref{thm:intro-uh}, Section~\ref{sec:lower} proves the identity and Theorem~\ref{thm:intro-lower}, Section~\ref{sec:closed} derives the closed formula at depth four, and Section~\ref{sec:problems} discusses what remains open.

Each of the classes treated here is infinite, contains semigroups of arbitrarily large conductor, and does not require verification of an exceptional set. In the first-level setting Svoray's four-generator theorem allows at most three left primitive elements besides $m$; the present results allow any number. Yang and Zhang \cite{YZ26} and Chatterjee, Mandal and Mohan \cite{CMM26} derive sufficient conditions for Wilf's inequality from the first Kunz layer $S\cap(m,2m)$ and from Ap\'ery sets. Their conditions do not involve $W_0$ and are different from the present ones.

\section{Preliminaries}\label{sec:prelim}

Throughout, $\N=\{0,1,2,\dots\}$ and $[\xi,\eta)=\{z\in\Z:\xi\le z<\eta\}$ for real $\xi,\eta$; similarly $[\xi,\eta]$ and $(\xi,\eta)$. Let $S$ be a numerical semigroup with multiplicity $m$, conductor $c$ and $n=|S\cap[0,c)|$, and let $e$ be its embedding dimension. Its minimal generators, also called atoms, are the elements of $S^*=S\setminus\{0\}$ that are not sums of two elements of $S^*$. Every sum of two elements of $S^*$ is at least $2m$, and every $z\ge c+m$ satisfies $z-m\in S^*$; so $m$ is a minimal generator and no minimal generator exceeds $c+m-1$. The \emph{depth} of $S$ is $q=\lceil c/m\rceil$, and $W(S)=e\,n-c$. For a set $G$ of positive integers we write $\langle G\rangle_c=\langle G\rangle\cup[c,\infty)$.

\subsection*{Eliahou's number}
Eliahou's proof of the case $c\le3m$ \cite{Eli18} passes through a lower bound $W_0$ for $W$. Let $\rho=qm-c$, $L=S\cap[0,c)$, let $P$ be the set of minimal generators, and let $D_q$ be the set of elements of $[c,c+m)$ that are sums of two elements of $S^*$. Following \cite[Def.~3.10]{Eli18}, put $W_0(S)=|P\cap L|\,|L|-q|D_q|+\rho$. The elements of $P\cap L$, that is, the minimal generators of $S$ smaller than $c$, are the \emph{left primitive elements} of $S$. Since $m$ is the least left primitive element, the conditions ``every left primitive element lies in $[m,m+\varepsilon)$'' and ``every left primitive element other than $m$ lies in $(m,m+\varepsilon)$'' are equivalent, and both forms are used below.

\begin{proposition}\label{prop:W0}
Let $S$ be a numerical semigroup, and let $A=m-|D_q|$. Then $A$ is the number of minimal generators of $S$ in $[c,c+m)$, and
\[
W(S)=W_0(S)+A\,(n-q)\ \ge\ W_0(S).
\]
\end{proposition}

\begin{proof}
Every element of $[c,c+m)$ lies in $S$, and it is a minimal generator exactly when it is not in $D_q$. No $z\ge c+m$ is one. Thus $e=|P\cap L|+A$, and $W=e\,n-qm+\rho=W_0+A(n-q)$. Moreover $0,m,\dots,(q-1)m$ lie in $L$, so $n\ge q$.
\end{proof}

Eliahou states the inequality $W\ge W_0$ \cite[Prop.~3.11]{Eli18}; the identity is implicit in its proof. Throughout, $A$ denotes the number of minimal generators in $[c,c+m)$; Lemmas~\ref{lem:uh-structure}(b) and~\ref{lem:fl-structure}(c) describe it in other terms.

The identity explains the role of $W_0$ throughout the paper. The two factors of $e\,n$ behave differently: $n$ is determined by $S\cap[0,c)$, while $e$ also counts the minimal generators in $[c,c+m)$, which are invisible below $c$. Eliahou's number discards these generators and keeps only the left primitive elements, paying instead with the set $D_q$ of points of $[c,c+m)$ that are already sums. Each generator in $[c,c+m)$ contributes $n-q\ge0$ to $W-W_0$. Thus $W_0\ge0$ is a statement about $S\cap[0,c)$ alone and is stronger than Wilf's inequality, and when $W_0$ is negative, the generators in $[c,c+m)$ are the only possible compensation. Both phenomena occur below: Section~\ref{sec:lower} proves $W_0\ge0$ in several configurations, and Section~\ref{sec:d4semi} shows how the generators in $[c,c+m)$ compensate when $W_0<0$.

\section{The upper half of the first level}\label{sec:d4semi}

In this section $S$ is a numerical semigroup of depth four, so $3m<c\le4m$, and we write
\[
c=3m+\delta,\qquad 1\le\delta\le m .
\]

If every left primitive element other than $m$ lies in the upper half $[m+\delta/2,m+\delta)$, then every sum of two of their offsets is at least $\delta$. Below $c$ the semigroup is therefore very rigid: it consists of $0$, the three translates $km+(X\cup\{0\})$ with $k=1,2,3$, and the pair sums in $2m+2X$. Lemma~\ref{lem:uh-structure} turns this into exact formulas for $n$, $e$ and $A$ in terms of $x$ and two sumset counts, and Theorem~\ref{thm:upperhalf} becomes an inequality between them.

\begin{theorem}\label{thm:upperhalf}
Let $S$ be a numerical semigroup of depth four with $c=3m+\delta$. Suppose that every left primitive element of $S$ other than $m$ lies in $[m+\delta/2,\ m+\delta)$, and let $x$ be the number of these elements. Let $A$ be the number of minimal generators of $S$ in $[c,c+m)$. Then
\[
W_0(S)+A\ \ge\ \begin{cases} m-1 & \text{if } x=0,\\ x-1 & \text{if } x\ge1.\end{cases}
\]
If $x\ge1$, then $W(S)\ge W_0(S)+A\ge0$ and $W(S)\ge x-1+A\,(n-5)$. In all cases $W(S)\ge0$, so $e(S)\,n(S)\ge c(S)$.
\end{theorem}

The hypothesis holds for the five numerical semigroups of genus at most $60$ with $W_0<0$, namely $\langle14,22,23\rangle_{56}$, $\langle16,25,26\rangle_{64}$, $\langle17,26,28\rangle_{68}$, $\langle17,27,28\rangle_{68}$ and $\langle18,28,29\rangle_{72}$; here $c=4m$ and $\delta=m$. It also holds for the infinite families of Eliahou and Fromentin \cite[Prop.~3.3]{EF19}, whose left primitive elements other than $m$ lie in $[(3m+1)/2,(5m-1)/3]$, again with $c=4m$.

\subsection*{Structure}
Let $X=\{a\ge1:\ m+a$ is a left primitive element of $S\}$. By hypothesis $X\subseteq[\delta/2,\delta)$, and $x=|X|$. Put $X_0=X\cup\{0\}$. For $j\ge1$, a multiset of $j$ elements of $X$ is a \emph{formal $j$-sum}, and the sum of its elements is its \emph{value}; write $jX$ for the set of values of formal $j$-sums. Let $T=\langle m,\,m+X\rangle$. Since the elements of $S$ below $c$ are the sums of left primitive elements, $S\cap[0,c)=T\cap[0,c)$ and $S=T\cup[c,\infty)$. With $0X=\{0\}$, every element of $T$ has the form $Nm+s$ with $s\in jX$ for some $0\le j\le N$.

Put
\[
\Pi=2X\setminus(m+X_0),\qquad v=|\Pi|,\qquad \Theta=\bigl(3X\cap[0,m+\delta)\bigr)\setminus\bigl(2X\cup(m+X_0)\bigr),\qquad \theta=|\Theta|,
\]
\[
\Sigma=(m+X_0)\cup2X\cup\bigl(3X\cap[0,m+\delta)\bigr).
\]

\begin{lemma}\label{lem:uh-structure}
\begin{enumerate}[label=\textup{(\alph*)}]
\item $n(S)=4+3x+v$.
\item $\Sigma\subseteq[\delta,m+\delta)$, $|\Sigma|=1+x+v+\theta$, and $T\cap[c,c+m)=3m+\Sigma$. Consequently $A=m-|\Sigma|$, and $A$ is the number of elements of $[c,c+m)$ that are not in $T$.
\item $e(S)=1+x+A$.
\end{enumerate}
Consequently $m=1+x+v+\theta+A$ and
\begin{equation}\label{eq:uh-W}
W(S)=e\,n-c=(1+x+A)(1+3x+v)-3v-3\theta-\delta .
\end{equation}
\end{lemma}

\begin{proof}
We use throughout that $\delta\le m$. Since $\delta/2\le\min X$ and $\max X\le\delta-1$, the sumsets are spread out: $2X\subseteq[\delta,2\delta-2]$, $3X\subseteq[3\delta/2,\infty)$ and $4X\subseteq[2\delta,\infty)$.

(a) Let $Nm+s\in T$ with $s\in jX$ and $j\le N$. For $N\ge4$ the element is at least $4m\ge c$. For $N=3$ it is below $c$ only when $s<\delta$, that is, when $s\in X_0$. For $N\le2$ it is always below $c$, because $2m+2\delta-2<3m+\delta$. This gives
\[
S\cap[0,c)=\{0\}\cup(m+X_0)\cup(2m+X_0)\cup(3m+X_0)\cup(2m+2X).
\]
The first four sets are pairwise disjoint and contain $1+3(1+x)$ elements together. An element $2m+s$ with $s\in2X$ lies neither in $m+X_0$, being larger than $m+\delta$, nor in $2m+X_0$, as $s\ge\delta>\max X$. It can coincide with $3m+t\in3m+X_0$, and this happens exactly when $s=m+t$. So the last set contributes $v$ new elements.

(b) By the bounds above, each of $m+X_0$, $2X$ and $3X\cap[0,m+\delta)$ lies in $[\delta,m+\delta)$, and so does $\Sigma$. It is the disjoint union of $m+X_0$, $\Pi$ and $\Theta$, of sizes $1+x$, $v$ and $\theta$, which gives $|\Sigma|=1+x+v+\theta$.

Now let $Nm+s\in T$ lie in $[c,c+m)=[3m+\delta,4m+\delta)$. Part~(a) forces $N\ge3$, and $N\ge5$ is excluded because $5m\ge c+m$. When $N=3$ we need $s\ge\delta$, so $s$ lies in $2X$, or in $3X$ below $m+\delta$. When $N=4$ we need $s<\delta$, so $s\in X_0$. Thus $T\cap[c,c+m)\subseteq3m+\Sigma$. The reverse inclusion is clear, since $4m+t$ with $t\in X_0$ and $3m+s$ with $s\in2X\cup3X$ lie in $T$, and $3m+\Sigma\subseteq[c,c+m)$. Finally, part~(c) identifies the minimal generators of $S$ in $[c,c+m)$ with the elements of $[c,c+m)\setminus T$, and there are $m-|\Sigma|$ of these.

(c) A sum of two nonzero elements of $S$ is at least $2m$, so $m$ and the elements $m+g$ with $g\in X$ are atoms. They are the only atoms below $c$. Above $c+m$ there are none, since $z-m\in S\setminus\{0\}$ for every such $z$. It remains to decide which $z\in[c,c+m)$ are atoms. An element of $T$ is not: it can be written $z=h+z'$ with $h$ a generator of $T$ and $z'\in T\setminus\{0\}$. Conversely, suppose $z=z_1+z_2$ with $z_1,z_2\in S\setminus\{0\}$. Both summands are at least $m$, hence below $c$, hence in $T$, and then $z\in T$. The atoms in $[c,c+m)$ are thus exactly the elements of $[c,c+m)\setminus T$, and $e=1+x+A$.

For the last formula, combine $|\Sigma|=m-A$ with~(b) to get $m=1+x+v+\theta+A$, and substitute $3m=3(1+x+v+\theta+A)$ into $W=(1+x+A)(4+3x+v)-3m-\delta$ yields \eqref{eq:uh-W}.
\end{proof}

\subsection*{Distribution of the sumsets}
Translation by $-3m$ maps $[c,c+m)$ onto $[\delta,m+\delta)$; the proof rests on how the sumsets of $X$ cover this interval.

\begin{lemma}\label{lem:uh-geometry}
Suppose $x\ge1$, and let $\gamma=\min X$.
\begin{enumerate}[label=\textup{(\alph*)}]
\item $\delta\le2\gamma$ and $v\le\binom{x+1}2$.
\item If $s\in\Theta$ and $s=a+b+b'$ with $a,b,b'\in X$, then $a+b$, $a+b'$ and $b+b'$ lie in $\Pi$.
\item $3\theta\le xv+x^2+x$.
\item If $\theta\ge1$, then $\gamma\le A+v+1$.
\end{enumerate}
\end{lemma}

\begin{proof}
(a) The first inequality is $\gamma\ge\delta/2$; the second counts multisets of size $2$ from $X$.

(b) We must rule out $a+b\in m+X_0$. The case $a+b=m$ would give $s=m+b'\in m+X_0$, which the definition of $\Theta$ excludes. The case $a+b=m+g$ with $g\in X$ would give $s=m+g+b'\ge m+2\gamma$, which is at least $m+\delta$ by~(a), whereas $s<m+\delta$. So $a+b\in\Pi$, and by symmetry the same holds for $a+b'$ and $b+b'$.

(c) We double count the pairs $(g,p)\in X\times\Pi$ with $g+p\in\Theta$. Plainly there are at most $xv$ of them, and the sum $g+p$ recovers the element of $\Theta$. Fix a representation $s=a+b+b'$ of each $s\in\Theta$. By~(b) it yields the pairs $(a,b+b')$, $(b,a+b')$ and $(b',a+b)$. These are three distinct pairs when $a,b,b'$ are distinct, two when exactly two of them coincide, and one when $a=b=b'$. At most $x(x-1)$ elements of $\Theta$ have a chosen representation $2a+b$ with $a\ne b$, and at most $x$ have one of the form $3a$. Therefore $3\theta-x(x-1)-2x\le xv$.

(d) The idea is that triple sums start late, and the gap they leave consists of minimal generators. Since $\Theta$ is a nonempty subset of $3X\cap[0,m+\delta)$, we have $3\gamma<m+\delta$, so the interval $J=[\delta,3\gamma)$ lies in $[\delta,m+\delta)$ and $A=|[\delta,m+\delta)\setminus\Sigma|\ge|J\setminus\Sigma|$. No element of $3X$ lies in $J$; inside $J$, the set $\Sigma$ meets only $m+X_0$ and $2X$. The first contributes at most the point $m$ and the integers of $[m+\gamma,3\gamma)$, of which there are at most $\max(0,2\gamma-m)\le2\gamma-\delta$ because $m\ge\delta$ and $2\gamma\ge\delta$. The second contributes at most $v$ points outside $m+X_0$. Counting,
\[
A\ \ge\ |J\setminus \Sigma|\ \ge\ (3\gamma-\delta)-1-(2\gamma-\delta)-v\ =\ \gamma-1-v .\qedhere
\]
\end{proof}

\subsection*{Proof of Theorem~\ref{thm:upperhalf}}
The difficulty is the term $-3\theta$ coming from triple sums. If $\theta=0$, the relation $\delta\le m=1+x+v+A$ already suffices. Otherwise Lemma~\ref{lem:uh-geometry}(c) controls $\theta$ by the pair sums $v$, and Lemma~\ref{lem:uh-geometry}(d) shows that triple sums leave a long uncovered stretch of $[\delta,m+\delta)$, so that $A$ is large enough to absorb $\delta$.

By Lemma~\ref{lem:uh-structure}, $n-5=3x+v-1$, and \eqref{eq:uh-W} splits as
\begin{equation}\label{eq:uh-F}
W(S)=F+A\,(n-5),\qquad F=(1+x)(1+3x+v)-3v-3\theta+2A-\delta .
\end{equation}
Comparing with $W(S)=W_0(S)+A\,(n-4)$ from Proposition~\ref{prop:W0}, we see that $F=W_0(S)+A$. When $x=0$ there are no sumsets, $v=\theta=0$ and $A=m-1$, so $F=2m-1-\delta\ge m-1$. From now on let $x\ge1$; we show $F\ge x-1$.

\emph{Case $\theta=0$.} Here $\delta\le m=1+x+v+A$ gives $2A-\delta\ge-(1+x+v)$, and
\[
F\ \ge\ (1+x)(1+3x+v)-3v-(1+x+v)\ =\ 3x(x+1)+(x-3)v .
\]
For $x\ge3$ the right side is at least $3x(x+1)$, far more than $x-1$. For $x\le2$ the coefficient of $v$ is negative, but $v\le\binom{x+1}2$ by Lemma~\ref{lem:uh-geometry}(a), which leaves $F\ge4$ when $x=1$ and $F\ge15$ when $x=2$.

\emph{Case $\theta\ge1$.} Now Lemma~\ref{lem:uh-geometry}(a) and~(d) give $\delta\le2\gamma\le2(A+v+1)$, that is, $2A-\delta\ge-2v-2$. Therefore
\[
F\ \ge\ (1+x)(1+3x+v)-3v-3\theta-2v-2\ =\ (1+x)(1+3x)+(x-4)v-3\theta-2 .
\]
Inserting the bound $3\theta\le xv+x^2+x$ of part~(c),
\[
F\ \ge\ (1+4x+3x^2)+(x-4)v-xv-x^2-x-2\ =\ 2x^2+3x-1-4v .
\]
and $4v\le2x(x+1)$ by part~(a), so again $F\ge x-1$.

This proves the bounds for $W_0(S)+A=F$. Wilf's inequality follows at once. For $x=0$, \eqref{eq:uh-W} reads $W(S)=m-\delta\ge0$. For $x\ge1$ we have $n\ge7$, and \eqref{eq:uh-F} gives $W(S)=F+A\,(n-5)\ge x-1+A\,(n-5)$ and $W(S)\ge F=W_0(S)+A\ge x-1\ge0$. \qed

\begin{remark}\label{rem:uh}
The term $A$ is necessary: $\langle14,22,23\rangle_{56}$ has $x=2$, $W_0=-1$ and $A=4$, so $W_0+A=3$.
\end{remark}

\section{An exact identity, and the lower half of the first level}\label{sec:lower}

In this section $S$ is a numerical semigroup of depth $q\ge3$, and we write
\[
c=(q-1)m+\delta,\qquad 1\le\delta\le m .
\]
We say that $S$ has \emph{first-level profile} if every left primitive element other than $m$ lies in $(m,m+\delta)$. In that case put $X=\{a\ge1:\ m+a$ is a left primitive element$\}\subseteq[1,\delta)$, $x=|X|$, $X_0=X\cup\{0\}$, $T=\langle m,\,m+X\rangle$ and $L=S\cap[0,c)$, so that $n=|L|$, and let $jX$ and formal $j$-sums be as in Section~\ref{sec:d4semi}. As in Section~\ref{sec:d4semi}, $L=T\cap[0,c)$ and $S=T\cup[c,\infty)$. At depth four we also use
\[
\Lambda=\{y\in[1,\delta):\ 3m+y\in S\},
\]
the set of nonzero offsets of the elements of $L$ in $[3m,c)$.

When some offsets lie below $\delta/2$, pair sums can fall back into the first level, and the direct count of Section~\ref{sec:d4semi} breaks down. We count instead residue by residue. For each residue $t$ modulo $m$ let $w_t$ be the least element of $S$ congruent to $t$; the elements of $S$ below $c$ in this class are $w_t,w_t+m,\dots$, so their number is determined by the level of $w_t$. Write $w_t$ as a sum of left primitive elements $m+g$. Its level is the number of summands plus the number of times the offsets carry past a multiple of $m$, corrected by one when the residue is at least $\delta$. Lemma~\ref{lem:fl-identity} records this bookkeeping exactly. In the resulting formula for $W_0$ the carries, counted by $\Omega$, form the only negative term, and each theorem of this section is proved by showing that every carry can be paid for by an unused pair. The main statements are the following.

\begin{theorem}\label{thm:lower}
Let $S$ be a numerical semigroup of depth $q\ge3$, with $c=(q-1)m+\delta$. If every left primitive element of $S$ lies in $[m,\ m+\delta/(q-2))$, then $W_0(S)\ge A_{\mathrm{hi}}\ge0$, with $A_{\mathrm{hi}}$ as defined below, and in particular $e(S)\,n(S)\ge c(S)$.
\end{theorem}

\begin{theorem}\label{thm:nonwrap}
Let $S$ be a numerical semigroup of depth four, with $c=3m+\delta$ and first-level profile. Suppose that every $s\in3X$ with
\[
m<s<m+\delta,\qquad s-m\notin\Lambda\cup4X
\]
can be written as $s=g+y$ with $g\in X$ and $y\in\Lambda$. Then $W_0(S)\ge A_{\mathrm{hi}}\ge0$, and in particular $e(S)\,n(S)\ge c(S)$. The hypothesis holds in particular if there are no $a\le b\le b'$ in $X$, not necessarily distinct, with $a+b\ge\delta$ and $m<a+b+b'<m+\delta$.
\end{theorem}

For the last assertion: if $a+b<\delta$, then $3m+(a+b)=(m+a)+(m+b)+m$ lies in $S$ and below $c$, so $a+b\in\Lambda$, whence $a+b+b'=b'+(a+b)\in X+\Lambda$. At depth four, Theorem~\ref{thm:lower} is therefore the case $X\subseteq[1,\delta/2)$ of Theorem~\ref{thm:nonwrap}. The criterion also holds when $3\max X\le m$. At depth three, Theorem~\ref{thm:lower} reproves a special case of Eliahou's theorem by elementary means.

\subsection*{Levels, lengths and offsets}
Eliahou's levels are the intervals $[0,\delta)$ and $[\delta+(k-1)m,\delta+km)$ for $k\ge1$. Accordingly, for an integer $z\ge0$ let $\lev(z)=0$ if $z<\delta$, and $\lev(z)=k$ if $z\in[\delta+(k-1)m,\ \delta+km)$ with $k\ge1$. Thus $z<c$ exactly when $\lev(z)\le q-1$. Let $R$ be the set of residues $t\in[1,m-1]$ for which $T$ contains an element of $[0,c+m)$ congruent to $t$, and for $t\in R\cup\{0\}$ let $w_t$ be the least such element, so $w_0=0$. Put
\[
A_{\mathrm{hi}}=\bigl|[\delta,m)\setminus R\bigr| .
\]

\begin{lemma}\label{lem:fl-structure}
Let $S$ have first-level profile and depth $q\ge3$.
\begin{enumerate}[label=\textup{(\alph*)}]
\item For $t\in R$, $w_t$ is the least element of $S$ congruent to $t$, $w_t-m\notin T$, and $1\le\lev(w_t)\le q$.
\item $n=\sum_{t\in R\cup\{0\}}\bigl(q-\lev(w_t)\bigr)$, where $\lev(w_0)=0$; in particular $n\ge q$.
\item $e(S)=1+x+A$, and $A=m-1-|R|$. Moreover $A_{\mathrm{hi}}$ is the number of minimal generators of $S$ in $[c,qm)$, so $0\le A_{\mathrm{hi}}\le A$.
\item If $z\ge0$ and $g\in X$, then $\lev(z+m+g)\ge\lev(z)+1$.
\end{enumerate}
\end{lemma}

\begin{proof}
(a) Because $T+m\subseteq T$, the elements of $T$ below $c+m$ congruent to $t$ form the progression $w_t,w_t+m,\dots$, and minimality of $w_t$ gives $w_t-m\notin T$. The least element of $S=T\cup[c,\infty)$ in the class of $t$ is $w_t$: this is clear when $w_t<c$, and when $w_t\in[c,c+m)$ it is the only element of that interval in its class. Finally, $\lev(w_t)\ge1$ because $w_t\ge m\ge\delta$, and $\lev(w_t)\le q$ because $w_t<c+m=qm+\delta$.

(b) Let $t\in R\cup\{0\}$. By~(a), $w_t$ is either $0$ or at least $\delta$, and adding $m$ raises the level by exactly one; so $\lev(w_t+km)=\lev(w_t)+k$. The elements of $L$ in the class of $t$ are the $w_t+km$ with $\lev(w_t)+k\le q-1$, and there are $q-\lev(w_t)$ of them. No other residue occurs in $L\subseteq T$. The class of $0$ alone gives $q$ elements, whence $n\ge q$.

(c) We argue as in Lemma~\ref{lem:uh-structure}(c): the atoms below $c$ are $m$ and the $m+g$ with $g\in X$, there are none from $c+m$ on, and an element of $[c,c+m)$ is an atom exactly when it lies outside $T$. In each residue class, $[c,c+m)$ has one element, and it lies in $T$ precisely for $t\in R\cup\{0\}$ (for $t=0$ it is $qm$). Hence $[c,c+m)$ contains $m-1-|R|$ atoms, and this number is $A$. Finally, the elements of $[c,qm)$ are the $(q-1)m+t$ with $t\in[\delta,m)$, so the atoms among them correspond to the residues in $[\delta,m)\setminus R$.

(d) Adding $m+g>m$ moves $z$ past the upper end of its level: if $z<\delta$ then $z+m+g>m\ge\delta$, and if $z\in[\delta+(k-1)m,\delta+km)$ then $z+m+g\ge\delta+km$.
\end{proof}

\subsection*{Representations and wrap residues}
Let $t\in R$. Since $w_t-m\notin T$ by Lemma~\ref{lem:fl-structure}(a), no representation of $w_t$ by generators of $T$ uses the generator $m$, and so $w_t=\sum_{h=1}^{k}(m+g_h)$ with all $g_h\in X$. Among such representations we fix one with the least offset $w_t-km$, equivalently with the greatest length $k$. This is the \emph{least-offset representation}, and $k=\len(t)$ is the \emph{length} of $t$. Lemma~\ref{lem:fl-identity} holds for any choice of representation, because $\len(t)+\omega_t=\lev(w_t)-[\,t\ge\delta\,]$ by \eqref{eq:lev-len} below, and the proof of Lemma~\ref{lem:slots} uses no property of the chosen representation. The least-offset choice is used in the proofs of Theorems~\ref{thm:nonwrap}, \ref{thm:oneupper} and~\ref{thm:twoupper}; since $W_0(S)$ is independent of this choice, so are the statements of these theorems. Put
\[
s_t=w_t-\len(t)\,m=\sum_h g_h,\qquad \omega_t=\lfloor s_t/m\rfloor,\qquad \Omega=\sum_{t\in R}\omega_t .
\]
Thus $s_t\equiv t\pmod m$, and $\omega_t$ counts the multiples of $m$ that the offset crosses. A residue $t\in R$ with $\omega_t\ge1$ is called a \emph{wrap residue}, or briefly a \emph{wrap}. At depth four no offset crosses two multiples of $m$ (see the proof of Theorem~\ref{thm:nonwrap}), so there $\Omega$ is simply the number of wraps. Finally let
\[
\Upsilon=x\,n-\sum_{t\in R}\len(t).
\]

\begin{lemma}[Exact identity]\label{lem:fl-identity}
If $S$ has first-level profile and depth $q\ge3$, then
\[
W(S)=\Upsilon-\Omega+A_{\mathrm{hi}}+A\,(n-q),\qquad\text{and}\qquad W_0(S)=\Upsilon-\Omega+A_{\mathrm{hi}} .
\]
\end{lemma}

\begin{proof}
Let $t\in R$ and write $\ell=\len(t)$, $s=s_t$, $\omega=\omega_t$. We first show
\begin{equation}\label{eq:lev-len}
\lev(w_t)=\len(t)+\omega_t+[\,t\ge\delta\,],
\end{equation}
where $[\,\cdot\,]$ is $1$ if the condition holds and $0$ otherwise. The level of the offset $s=t+\omega m$ is easy to read off. For $t\ge\delta$ it lies in $[\delta+\omega m,\ \delta+(\omega+1)m)$, because $t<m$. For $t<\delta$ it lies below $\delta$ when $\omega=0$, and in $[\delta+(\omega-1)m,\ \delta+\omega m)$ when $\omega\ge1$. Put $\mu=\omega+[t\ge\delta]$. Then $\lev(s)=\mu$ in every case. If $\mu\ge1$, it follows that $w_t=\ell m+s\in[\delta+(\ell+\mu-1)m,\ \delta+(\ell+\mu)m)$. If $\mu=0$, then $w_t\in[\ell m,\ \ell m+\delta)$, which lies in level $\ell$ because $m\ge\delta$. Either way \eqref{eq:lev-len} holds.

Summing \eqref{eq:lev-len} over $R$, note that $\sum_{t\in R}[t\ge\delta]=|R\cap[\delta,m)|=m-\delta-A_{\mathrm{hi}}$. With Lemma~\ref{lem:fl-structure}(b) this gives
\[
n=q+q|R|-\sum_{t\in R}\len(t)-\Omega-(m-\delta-A_{\mathrm{hi}}).
\]
Using $|R|=m-1-A$, $e=1+x+A$ and $c=(q-1)m+\delta$,
\[
W-\Upsilon=(1+A)\,n-(q-1)m-\delta+\sum_{t\in R}\len(t)
=A\,n-qA-\Omega+A_{\mathrm{hi}} .
\]
This is the first identity, and the second follows from $W=W_0+A(n-q)$ (Proposition~\ref{prop:W0}).
\end{proof}

\begin{remark}\label{rem:carries}
Svoray also writes $W$ exactly, building on an observation of Zhai \cite{Zha11}. His sum runs over the points $\mathbf p$ of the Ap\'ery diagram $I$: by \cite[(4.8)]{Svo26}, $W=\sum_{\mathbf p\in I}\bigl(\sum_jC_j(\mathbf p)-\kappa(\mathbf p)\bigr)$, where the carry $\kappa(\mathbf p)=\lfloor\sum_ir_i(\mathbf p)/m\rfloor$ counts the multiples of $m$ produced by adding the residues $r_i(\mathbf p)$ of the generators in $\mathbf p$. Our $\omega_t$ plays the role of $\kappa(\mathbf p)$. The identities differ in three respects. Svoray's runs over the whole diagram and labels it by all minimal generators. The present one is confined to first-level profiles and uses only the left primitive elements; the minimal generators in $[c,c+m)$ enter only through $A$ and $A_{\mathrm{hi}}$. His terms $C_j(\mathbf p)$ are integer parts attached to each generator occurring in $\mathbf p$, whereas $\Upsilon$ counts the unused slots of an explicit injection (Lemma~\ref{lem:slots}). Finally, the present identity also yields an exact formula for $W_0$.
\end{remark}

\subsection*{Slots}
The term $xn$ in $\Upsilon$ suggests pairing each left primitive element $m+g\ne m$ with each element of $L$. A \emph{slot} is such a pair $(g,z)$, with $g\in X$ and $z\in L$; there are $xn$ of them. The residue $u$ of $z$ lies in $R\cup\{0\}$, as $L\subseteq T$, so $z=w_u+(j-1)m$ for a unique $j\ge1$, the \emph{index} of the slot. Its \emph{value} is $\val(g,z)=w_u+j(m+g)=z+m+jg$, which is at least $z+m+g$. Think of the slot as the sum obtained from $w_u$ by adding $j$ copies of $m+g$.

\begin{lemma}\label{lem:slots}
Let $S$ have first-level profile and depth $q\ge3$. Then $\Upsilon$ is at least the number $\mathcal V_{\mathrm{all}}$ of slots $(g,z)$ with $\val(g,z)\ge c+m$; moreover
\[
\Upsilon\ \ge\ \mathcal V_{\mathrm{all}}\ \ge\ \mathcal V:=\sum_{g\in X}\bigl|L\cap[c-g,\,c)\bigr| .
\]
\end{lemma}

\begin{proof}
Let $\mathcal Q$ be the set of pairs $(t,i)$ with $t\in R$ and $1\le i\le\len(t)$, one for each summand of each chosen representation. As $\Upsilon=xn-|\mathcal Q|$, it suffices to inject $\mathcal Q$ into the slots of value less than $c+m$. Fix $t\in R$ and its representation $w_t=\sum_h(m+g_h)$. For $g\in X$ call the indices $h$ with $g_h=g$ the \emph{positions} of $g$, and let $r_g\ge1$ be their number. We send these positions, in increasing order, to the slots $(g,z_j)$ with $1\le j\le r_g$, where
\[
p_j=w_t-j(m+g),\qquad z_j=p_j+(j-1)m .
\]
We check that $(g,z_j)$ is a slot of index $j$ and value $w_t$. The element $p_j$ is a sum of generators, so it lies in $T$, and $p_j<c+m$. It is moreover the least element of its class: if $p_j-m$ were in $T$, so would be $w_t-m=(p_j-m)+j(m+g)$, against Lemma~\ref{lem:fl-structure}(a). Hence $p_j=w_u$, where $u$ is the residue of $p_j$. Applying Lemma~\ref{lem:fl-structure}(d) $j$ times gives $\lev(w_t)\ge\lev(p_j)+j$, and therefore $\lev(z_j)=\lev(p_j)+j-1\le\lev(w_t)-1\le q-1$. So $z_j\in L$, the slot $(g,z_j)$ has index $j$, and its value is $p_j+j(m+g)=w_t<c+m$. Explicitly, $z_j=w_t-m-jg$.

The map is injective. From an image slot we recover $t$, through its value $w_t$, and the slot itself records $g$ and the index $j$. Different positions of the same $g$ receive different indices.

The inequality $\mathcal V\le\mathcal V_{\mathrm{all}}$ is immediate: for $z\in L\cap[c-g,c)$ the value of $(g,z)$ is at least $z+m+g\ge c+m$.
\end{proof}

Lemmas~\ref{lem:fl-identity} and~\ref{lem:slots} combine as follows:
\begin{equation}\label{eq:charge}
\Omega\le \mathcal V_{\mathrm{all}}\quad\Longrightarrow\quad W_0(S)\ge A_{\mathrm{hi}}\ge0\quad\text{and}\quad W(S)\ge A_{\mathrm{hi}}+A(n-q)\ge0 .
\end{equation}
Theorems~\ref{thm:lower}, \ref{thm:nonwrap}, \ref{thm:oneupper} and~\ref{thm:twoupper} are proved by assigning each wrap $t$ injectively to a slot of value at least $c+m$; this gives $\Omega\le\mathcal V_{\mathrm{all}}$ as soon as $\omega_t=1$ for every wrap.

\subsection*{Proofs of Theorems~\ref{thm:lower} and~\ref{thm:nonwrap}}
Both theorems concern first-level profiles; for Theorem~\ref{thm:lower} this is because $\delta/(q-2)\le\delta$. Let $t$ be a wrap, with $k=\len(t)$ and $s=s_t\ge m$. From $w_t=km+s<c+m=qm+\delta$ we get $k\le q-1$, since $k\ge q$ would force $w_t\ge(q+1)m$. We also get $s<(q-k)m+\delta$.

The plan is to delete one summand $m+g$ from the representation of $w_t$ and to read the rest as an element $z$ of the top level. Precisely, we look for $g\in X$ and $z\in L\cap[c-g,c)$ such that
\begin{equation}\label{eq:assign}
g+\bigl(z-(q-1)m\bigr)=s_t .
\end{equation}
Since $s_t\equiv t\pmod m$, the pair determines $t$ through \eqref{eq:assign}, so any such assignment is injective, and by Lemma~\ref{lem:slots} its slots have value at least $c+m$. If in addition $\omega_t=1$ for every wrap, then $\Omega\le\mathcal V\le\mathcal V_{\mathrm{all}}$.

\emph{Proof of Theorem~\ref{thm:lower}.} When $X=\emptyset$ there are no residues in $R$, so $\Omega=0$ and \eqref{eq:charge} applies directly. Otherwise put $\Gamma=\max X<\delta/(q-2)$. Small offsets cannot wrap quickly: a wrap of length $k\le q-2$ would have $s\le(q-2)\Gamma<\delta\le m$, which is impossible. So every wrap has length $q-1$, and then $s<m+\delta$, so that $\omega_t=1$. Write $w_t=\sum_{h=1}^{q-1}(m+g_h)$, delete the first summand, and put $g=g_1$, $s'=\sum_{h\ge2}g_h$ and $z=(q-1)m+s'$. As $s'\le(q-2)\Gamma<\delta$, the element $z$ lies below $c$. It lies in $T$ because $(q-2)m+s'$ is a sum of $q-2$ generators. And $s'+g=s\ge\delta$ gives $z\ge c-g$. Thus \eqref{eq:assign} holds with $z\in L\cap[c-g,c)$, and \eqref{eq:charge} yields the theorem.

\emph{Proof of Theorem~\ref{thm:nonwrap}.} Now $q=4$, and the representations are least-offset. Since $s\ge m\ge\delta>\max X$, a wrap has length $2$ or $3$. In both cases $s<m+\delta$, by the bound above when $k=3$ and because $s\le2\delta-2$ when $k=2$. So again $\omega_t=1$.

For a wrap of length $2$, write $s=g+g'$ with $g\le g'$ in $X$ and take $z=3m+g'=(m+g')+2m$. It lies in $T$, it is below $c$ as $g'<\delta$, and $z\ge c-g$ as $g+g'=s\ge\delta$.

A wrap of length $3$ has $s\in3X$, $w_t=4m+t$ and $s=m+t$ with $1\le t<\delta$, so $m<s<m+\delta$. Two cases of the hypothesis are excluded by minimality. If $t$ were in $\Lambda$, the element $3m+t$ of $T$ would undercut $w_t$ in its class. If $t$ were in $4X$, the element $w_t$ would have a representation of length $4$ and offset $t<s$, against the least-offset choice. So the hypothesis applies and gives $s=g+y$ with $g\in X$ and $y\in\Lambda$. The element $z=3m+y$ lies in $S$ by definition of $\Lambda$, and below $c$ since $y<\delta$; and $g+y=s\ge\delta$ gives $z\ge c-g$.

Every wrap therefore satisfies \eqref{eq:assign}, and the theorem follows from \eqref{eq:charge}. \qed

\subsection*{The standard assignment}
From now on $q=4$. In Theorem~\ref{thm:nonwrap} every wrap can be charged by deleting one summand. This fails only for triple sums whose pair sums all reach $\delta$. The remaining proofs consist in finding room for these. A wrap is called \emph{regular} if $s_t\in X+\Lambda$, and \emph{exceptional} otherwise. The \emph{standard assignment} is the charging used in the proof of Theorem~\ref{thm:nonwrap}. A regular wrap of length $2$, with a fixed decomposition $s_t=g+g'$ and $g\le g'$, goes to the slot $(g,3m+g')$. A regular wrap of length $3$, with a fixed decomposition $s_t=g+y$, $g\in X$, $y\in\Lambda$, goes to $(g,3m+y)$. That proof shows that these slots have value at least $c+m$ and that the assignment is injective, and it uses only the decompositions, not the hypothesis of the theorem. Since $X\subseteq\Lambda$, every wrap with $\len(t)=2$ is regular. We record which slots are occupied by the standard assignment.

\begin{lemma}\label{lem:occupied}
Let $S$ have depth four and first-level profile. A slot occupied by the standard assignment is either $(g,3m+g')$ with $g\le g'$ in $X$ and $g+g'\ge m$, coming from a wrap with $\len(t)=2$, or $(g,3m+y)$ with $y\in\Lambda\setminus X$, coming from a wrap with $\len(t)=3$. In particular no slot $(g,3m)$ is occupied, no slot with second coordinate in $2m+X_0$ is occupied, and a slot $(g,3m+y)$ with $y\in X$ is occupied only if $g\le y$ and $g+y\ge m$.
\end{lemma}

\begin{proof}
For wraps of length $2$ there is nothing to prove beyond $s_t\ge m$. Let $t$ be a regular wrap of length $3$ with $s_t=g+y$, and suppose that $y\in X$. Then $s_t$ is a pair sum at least $m$, so $3m+t=2m+s_t$ lies in $T$ and $t\in\Lambda$. But $w_t=4m+t$, and $3m+t\in T$ contradicts Lemma~\ref{lem:fl-structure}(a). So $y\in\Lambda\setminus X$. The other assertions follow because every occupied slot has second coordinate in $3m+\Lambda$, and $0\notin\Lambda$.
\end{proof}

\begin{theorem}\label{thm:oneupper}
Let $S$ be a numerical semigroup of depth four, with $c=3m+\delta$ and first-level profile, and suppose that at most one left primitive element of $S$ lies in $[m+\delta/2,\ m+\delta)$. Then $W_0(S)\ge A_{\mathrm{hi}}\ge0$, and in particular $e(S)\,n(S)\ge c(S)$.
\end{theorem}

\begin{proof}
We work with least-offset representations and charge the regular wraps by the standard assignment, so only exceptional wraps need attention. Such a wrap $t$ has length $3$ and offset $s_t=a+b+b'$ with $a\le b\le b'$ in $X$. The pair sum $a+b$ is at least $\delta$, for otherwise it would lie in $\Lambda$ and make $t$ regular. Both $b$ and $b'$ are therefore at least $\delta/2$, and the hypothesis leaves only one choice: $b=b'=\beta$, the unique element of $X\cap[\delta/2,\delta)$. Consequently $a=s_t-2\beta$ is determined by $t$, and it suffices to give each possible $a$ its own free slot.

If $a<\beta$, take the slot $(\beta,\,3m+a)$; it exists because $3m+a\in L$. Since $w_a=m+a$, it has index $3$ and value $4m+a+3\beta$, which is at least $c+m$ because $a+\beta\ge\delta$. Lemma~\ref{lem:occupied} shows that it is free, as $\beta>a$.

If $a=\beta$, the slot $(\beta,\,3m)$ serves. Its index is $4$, its value $4(m+\beta)\ge4m+2\delta$ exceeds $c+m$, and by Lemma~\ref{lem:occupied} no slot $(g,3m)$ is occupied by the standard assignment.

Different exceptional wraps have different $a$ and so receive different slots. Every wrap now has its own slot of value at least $c+m$, and \eqref{eq:charge} finishes the proof.
\end{proof}

\begin{example}\label{ex:slots}
Let $S=\langle7,9,11\rangle_{27}$, so that $q=4$, $m=7$, $\delta=6$ and $X=\{2,4\}$; only $4$ lies in the upper half $[3,6)$. Here
\[
L=\{0,7,9,11,14,16,18,20,21,22,23,25\},
\]
so $n=12$ and $\Lambda=\{1,2,4\}$. Every residue modulo $7$ occurs in $T\cap[0,c+m)$, so $A=A_{\mathrm{hi}}=0$. The least elements and their least-offset representations are
\begin{gather*}
w_2=m+2,\qquad w_4=m+4,\qquad w_6=(m+2)+(m+4),\\
w_1=2(m+4),\qquad w_3=(m+2)+2(m+4),\qquad w_5=3(m+4),
\end{gather*}
with lengths $1,1,2,2,3,3$. Hence $\Upsilon=2\cdot12-12=12$. The wraps are $t=1,3,5$, with offsets $8$, $10$ and $12$, so $\Omega=3$ and Lemma~\ref{lem:fl-identity} gives $W_0(S)=12-3+0=9$; the definition gives the same value, $3\cdot12-4\cdot7+1=9$. The wrap $1$ is regular, as $8=4+4\in X+\Lambda$, and the standard assignment sends it to $(4,3m+4)=(4,25)$. The wraps $3$ and $5$ are exceptional, since $10-2$, $10-4$, $12-2$ and $12-4$ are not in $\Lambda$. The proof of Theorem~\ref{thm:oneupper}, with $\beta=4$, sends the wrap $3$, where $s_3=2+4+4$, to $(4,3m+2)=(4,23)$, and the wrap $5$, where $s_5=4+4+4$, to $(4,3m)=(4,21)$. The three slots have values $44$, $42$ and $44$, all at least $c+m=34$. The slot $(4,21)$ has index $4$; it is not counted by $\mathcal V$, since $21<c-4$, which is why the proofs work with $\mathcal V_{\mathrm{all}}$.
\end{example}

\begin{theorem}\label{thm:twoupper}
Let $S$ be a numerical semigroup of depth four, with $c=3m+\delta$ and first-level profile, and suppose that exactly two left primitive elements, $m+\beta_1<m+\beta_2$, lie in $[m+\delta/2,\ m+\delta)$. Assume one of the following:
\begin{enumerate}[label=\textup{(\alph*)}]
\item $2\beta_2<m$;
\item some left primitive element lies in $(m,\ m+\delta/2)$, and at most nine elements $a\in X$ satisfy
\[
m-\beta_1\ <\ a\ <\ \min\{\delta/4,\ m+\delta-2\beta_2\}.
\]
\end{enumerate}
Then $W_0(S)\ge A_{\mathrm{hi}}\ge0$, and in particular $e(S)\,n(S)\ge c(S)$.
\end{theorem}

The interval in~(b) is empty when $\beta_1\le m-\delta/4$ or $2\beta_2\ge\beta_1+\delta$; then (b) only asks for a left primitive element in the lower half. The constant nine is the number of auxiliary slots provided by item~(3) of the proof. We do not know whether this part of~(b) is needed; Remark~\ref{rem:matching} describes a possible approach to removing it. A hypothesis of this kind is necessary: $\langle14,22,23\rangle_{56}$ has $X=\{8,9\}$, both in the upper half, $2\beta_2\ge m$ and $W_0=-1$. Example~\ref{ex:lowerneg} shows that the number two of upper-half elements cannot be replaced by three.

The proof follows that of Theorem~\ref{thm:oneupper}, with more cases. An exceptional wrap now has one of seven forms, and each form has a natural slot (Table~\ref{tab:hard}). Two of these slots may already be taken by the standard assignment. Such conflicts are resolved by moving the exceptional wrap to an auxiliary slot. Auxiliary slots are available in every case except the small case of the proof, where some lower element $a$ with $4a<\delta$ satisfies $a+\beta_1\ge m$; there exactly nine are guaranteed, which is the origin of hypothesis~(b).

\begin{proof}
As before, representations are least-offset and regular wraps are charged by the standard assignment. Write $U=\{\beta_1,\beta_2\}$ and $X_-=X\setminus U\subseteq[1,\delta/2)$.

\emph{Exceptional wraps and their slots.} Exactly as in the proof of Theorem~\ref{thm:oneupper}, an exceptional wrap has length $3$ and offset $s_t=a+b+b'$ with $a\le b\le b'$ in $X$ and $a+b\ge\delta$. Now $b$ and $b'$ lie in $U$, and $s_t$ is the value of one of seven formal sums:
\[
a+2\beta_1,\quad a+\beta_1+\beta_2,\quad a+2\beta_2\ \ (a\in X_-),\qquad 3\beta_1,\quad 2\beta_1+\beta_2,\quad \beta_1+2\beta_2,\quad 3\beta_2 .
\]
For each exceptional wrap fix one of these formal sums with value $s_t$, called its \emph{form}. Below, a formal sum is called \emph{active} if it is the form of some exceptional wrap; an active formal sum has value in $(m,m+\delta)$. Table~\ref{tab:hard} assigns to each form a slot, its index, and the reason why its value is at least $c+m$. A slot $(g,3m)$ has index $4$ and value $4m+4g$; a slot $(g,3m+y)$ with $y\in X$ has index $3$, since $w_y=m+y$, and value $4m+y+3g$.

\begin{table}[ht]
\centering
\begin{tabular}{@{}llll@{}}
\toprule
form & slot & value & why $\ge c+m=4m+\delta$\\
\midrule
$a+\beta_1+\beta_2$ & $(\beta_2,3m+a)$ & $4m+a+3\beta_2$ & $3\beta_2\ge3\delta/2$\\
$a+2\beta_2$ & $(\beta_1,3m+a)$ & $4m+a+3\beta_1$ & $3\beta_1\ge3\delta/2$\\
$a+2\beta_1$ & $(a,3m+\beta_1)$ & $4m+\beta_1+3a$ & $a+\beta_1\ge\delta$\\
$3\beta_1$ & $(\beta_1,3m)$ & $4m+4\beta_1$ & $4\beta_1\ge2\delta$\\
$2\beta_1+\beta_2$ & $(\beta_2,3m+\beta_1)$ & $4m+\beta_1+3\beta_2$ & $3\beta_2\ge3\delta/2$\\
$\beta_1+2\beta_2$ & $(\beta_2,3m)$ & $4m+4\beta_2$ & $4\beta_2\ge2\delta$\\
$3\beta_2$ & $(\beta_2,3m+\beta_2)$ & $4m+4\beta_2$ & $4\beta_2\ge2\delta$\\
\bottomrule
\end{tabular}
\caption{Slots for the forms of exceptional wraps ($a\in X_-$). In the third row $a+\beta_1\ge\delta$ holds because the form is active.}\label{tab:hard}
\end{table}

No two rows of Table~\ref{tab:hard} give the same slot. The first three slots have the distinct first coordinates $\beta_2$, $\beta_1$ and $a$. Each of them involves $a$, which none of the last four does, as $a\notin U$. The last four, $(\beta_1,3m)$, $(\beta_2,3m+\beta_1)$, $(\beta_2,3m)$ and $(\beta_2,3m+\beta_2)$, are visibly distinct. Within one row, different wraps have different $a$. So the exceptional wraps receive distinct slots.

\emph{Conflicts with the standard assignment.} Lemma~\ref{lem:occupied} clears most rows of the table. The slots $(\beta_i,3m+a)$ are free because $\beta_i>a$, the slot $(\beta_2,3m+\beta_1)$ because $\beta_2>\beta_1$, and the slots $(\beta_i,3m)$ in any case. Only two conflicts remain possible:
\begin{enumerate}[label=\textup{(\roman*)}]
\item $3\beta_2$ is active, and the wrap with $s_t=2\beta_2$ occupies $(\beta_2,3m+\beta_2)$;
\item $a+2\beta_1$ is active, and the wrap with $s_t=a+\beta_1$ occupies $(a,3m+\beta_1)$, which forces $a+\beta_1\ge m$.
\end{enumerate}
Under hypothesis~(a) every pair sum is below $m$, so no wrap has length $2$ and neither conflict can occur. We assume~(b) from now on.

\emph{Auxiliary slots.} To resolve the conflicts we need spare slots of value at least $c+m$. There are three sources.
\begin{enumerate}[label=\textup{(\arabic*)}]
\item A lower element $a\in X_-$ with $4a\ge\delta$ supplies $(a,3m)$ and $(a,3m+a)$, both of value $4m+4a\ge c+m$. Neither appears in Table~\ref{tab:hard}, and Lemma~\ref{lem:occupied} shows both are free, since $2a<\delta\le m$.
\item A form of the table that is not active leaves its slot unused. Thus $(\beta_2,3m+a)$ is spare when $a+\beta_1+\beta_2$ is not active, and $(\beta_1,3m+a)$ when $a+2\beta_2$ is not.
\item Call it the \emph{small case} when some $a\in X_-$ with $4a<\delta$ satisfies $a+\beta_1\ge m$. Then $\beta_1>m-\delta/4$, and $m\ge\delta$ yields
\[
3\beta_1\ >\ 3m-3\delta/4\ \ge\ m+\delta .
\]
So no sum of three elements of $U$ lies in $(m,m+\delta)$. None of the last four forms of Table~\ref{tab:hard} is active, and $(\beta_1,3m)$, $(\beta_2,3m)$ and $(\beta_2,3m+\beta_1)$ are spare. Six more come from the second level: for $\beta,\beta'\in U$, the slots $(\beta,2m)$ and $(\beta,2m+\beta')$ are free by Lemma~\ref{lem:occupied} and do not occur in the table. They have indices $3$ and $2$ and values $3m+3\beta$ and $3m+\beta'+2\beta$, both at least $3m+3\beta_1>c+m$. In the small case there are thus nine auxiliary slots.
\end{enumerate}

\emph{Eliminating conflict~(ii).} First, $a+\beta_1=m$ is impossible: it would give $s_t=m+\beta_1$ and $t=\beta_1\in X$, which is not a wrap. So $a+\beta_1>m$. We move the exceptional wrap of form $a+2\beta_1$ to a new slot as follows.
\begin{itemize}
\item If $a+\beta_1+\beta_2$ or $a+2\beta_2$ is not active, take the matching slot of~(2).
\item Otherwise, if $4a\ge\delta$, take $(a,3m)$ from~(1).
\item In the remaining case $4a<\delta$ and $a+2\beta_2$ is active, so its value is below $m+\delta$ and $m-\beta_1<a<\min\{\delta/4,m+\delta-2\beta_2\}$. This is the small case. Hypothesis~(b) allows at most nine such $a$, and the nine slots of~(3) accommodate them all.
\end{itemize}

\emph{Eliminating conflict~(i).} This conflict needs $3\beta_2<m+\delta$, hence $3\beta_1<m+\delta$, which rules out the small case. Hypothesis~(b) provides some $a\in X_-$. We fix one and move the exceptional wrap of form $3\beta_2$ as follows.
\begin{itemize}
\item If $4a\ge\delta$, take $(a,3m+a)$ from~(1).
\item Suppose $4a<\delta$. Then $a+\beta_2<m$; otherwise $\beta_2>m-\delta/4$ and, as in~(3), $3\beta_2>m+\delta$. If $a+2\beta_2$ is active, its pair sum $a+\beta_2$ reaches $\delta$, and we use $(a,3m+\beta_2)$. This slot has index $3$ and value $4m+\beta_2+3a\ge c+m$. It is not in Table~\ref{tab:hard}, and it is free by Lemma~\ref{lem:occupied} because $a+\beta_2<m$. If $a+2\beta_2$ is not active, $(\beta_1,3m+a)$ is spare by~(2).
\end{itemize}

\emph{Conclusion.} It remains to see that no slot is used twice. The standard assignment is injective, and its slots meet those of Table~\ref{tab:hard} only in conflicts~(i) and~(ii). Table~\ref{tab:conflicts} lists the replacement slots.

\begin{table}[ht]
\centering
\begin{tabular}{@{}llll@{}}
\toprule
conflict & condition & slot used & source\\
\midrule
(ii), form $a+2\beta_1$ & $a+\beta_1+\beta_2$ not active & $(\beta_2,3m+a)$ & item~(2)\\
(ii), form $a+2\beta_1$ & $a+2\beta_2$ not active & $(\beta_1,3m+a)$ & item~(2)\\
(ii), form $a+2\beta_1$ & both active, $4a\ge\delta$ & $(a,3m)$ & item~(1)\\
(ii), form $a+2\beta_1$ & both active, $4a<\delta$ & one of nine slots & item~(3)\\
(i), form $3\beta_2$ & $4a\ge\delta$ & $(a,3m+a)$ & item~(1)\\
(i), form $3\beta_2$ & $4a<\delta$, $a+2\beta_2$ active & $(a,3m+\beta_2)$ & direct\\
(i), form $3\beta_2$ & $4a<\delta$, $a+2\beta_2$ not active & $(\beta_1,3m+a)$ & item~(2)\\
\bottomrule
\end{tabular}
\caption{Reassignment of the exceptional wraps involved in conflicts~(i) and~(ii). In conflict~(i), $a$ is one fixed element of $X_-$.}\label{tab:conflicts}
\end{table}

These replacements are distinct from one another and from every other assigned slot, for the following reasons.
\begin{itemize}
\item In~(ii), the slots $(\beta_2,3m+a)$, $(\beta_1,3m+a)$ and $(a,3m)$ carry $a$ as a coordinate and are assigned to no other wrap: the first two would serve only the forms $a+\beta_1+\beta_2$ and $a+2\beta_2$, which are then not active, and $(a,3m)$ differs from $(\beta_1,3m)$ and $(\beta_2,3m)$. Distinct $a$ give distinct slots.
\item The nine slots of~(3) are free and differ from every slot $(\cdot,3m+a)$ or $(a,\cdot)$ with $a\in X_-$. They go injectively to the at most nine elements $a$ that need them.
\item When conflict~(i) occurs we are not in the small case, so the slots of~(3) play no role. The element $a$ fixed in~(i) receives $(a,3m+a)$, $(a,3m+\beta_2)$ or $(\beta_1,3m+a)$. The first cannot clash with~(ii), whose only slots of the form $(a,\cdot)$ are $(a,3m)$. The second has second coordinate $3m+\beta_2$, and no slot of Table~\ref{tab:hard} or of~(ii) with first coordinate in $X_-$ has that. The third is used only when $4a<\delta$; then $a+\beta_1\le a+\beta_2<m$, so conflict~(ii) does not arise for this $a$.
\end{itemize}
All wraps have now been placed in distinct slots of value at least $c+m$. By \eqref{eq:charge}, $W_0(S)\ge A_{\mathrm{hi}}\ge0$.
\end{proof}

\begin{corollary}\label{cor:halves}
Let $S$ be a numerical semigroup of depth four, with $c=3m+\delta$, whose left primitive elements other than $m$ lie in $(m,m+\delta)$. Then $e(S)\,n(S)\ge c(S)$ in each of the following cases:
\begin{enumerate}[label=\textup{(\arabic*)}]
\item at most one of them lies in $[m+\delta/2,\ m+\delta)$, in particular if all of them lie in $(m,m+\delta/2)$;
\item all of them lie in $[m+\delta/2,\ m+\delta)$;
\item exactly two lie in $[m+\delta/2,\ m+\delta)$, and hypothesis~(a) or~(b) of Theorem~\ref{thm:twoupper} holds.
\end{enumerate}
In cases~\textup{(1)} and~\textup{(3)} moreover $W_0(S)\ge0$, and in case~\textup{(2)} $W_0(S)+A\ge0$.
\end{corollary}

\begin{proof}
Case (1) is Theorem~\ref{thm:oneupper}, case~(2) is Theorem~\ref{thm:upperhalf}, and case~(3) is Theorem~\ref{thm:twoupper}.
\end{proof}

\begin{remark}\label{rem:lower}
By Lemma~\ref{lem:fl-identity}, a depth-four semigroup with first-level profile satisfies Wilf's inequality if and only if
\[
\Omega\ \le\ \Upsilon+A_{\mathrm{hi}}+A\,(n-4).
\]
The standard assignment sends every regular wrap to its own slot. The remaining wraps come from triple sums $a+b+b'$ in $(m,m+\delta)$ whose pair sums all reach $\delta$. Deleting a summand leaves an offset of at least $\delta$, so the assignment~\eqref{eq:assign} fails for them; in the upper half the proof of Theorem~\ref{thm:upperhalf} compensates for these wraps by the minimal generators in $[c,c+m)$ instead. The two largest summands of such a wrap lie in $[\delta/2,\delta)$. An open case therefore has at least two left primitive elements in the upper half and at least one in the lower half, and Theorem~\ref{thm:twoupper} settles those with exactly two in the upper half under hypothesis~(a) or~(b).
\end{remark}

\begin{remark}\label{rem:matching}
Since $\Omega$ is the number of wraps at depth four, by \eqref{eq:charge} the conclusion $W_0\ge A_{\mathrm{hi}}$ needs only the count
\[
\#\{\text{wraps}\}\ \le\ \mathcal V_{\mathrm{all}} .
\]
The assignment arguments above establish this count by exhibiting slots, and any slot of value at least $c+m$ may be used for any wrap. For instance, a slot $(g,3m+y)$ with $y\in\Lambda$ has value at least $4m+y+g$, hence at least $c+m$ whenever $g+y\ge\delta$; these are the slots counted by $\mathcal V$. This gives a route to removing the hypothesis ``at most nine'' from Theorem~\ref{thm:twoupper}. In the small case, consider the lower summands $a$ with $4a<\delta\le m<a+\beta_1$ and $a+2\beta_2<m+\delta$. It would suffice to find, for each of them, one further slot of value at least $c+m$ that is used neither in Table~\ref{tab:hard} nor by the standard assignment.
\end{remark}

\section{A closed formula for \texorpdfstring{$W_0$}{W0}, and sharpness}\label{sec:closed}

In this section $S$ is a numerical semigroup of depth four with $c=3m+\delta$ and first-level profile, and $X$, $x$, $T$, $L$ and $jX$ are as in Sections~\ref{sec:d4semi} and~\ref{sec:lower}. Put
\[
B=\{0\}\cup X\cup 2X,\qquad
\Lambda_3=\bigl(\{0\}\cup X\cup2X\cup3X\bigr)\cap[0,\delta),\qquad
\Lambda_4=\Lambda_3\cup\bigl(4X\cap[0,\delta)\bigr),
\]
and
\[
D'=\bigl((2X\cup3X)\cap[\delta,m+\delta)\bigr)\ \cup\ (m+\Lambda_4).
\]
By Proposition~\ref{prop:closed} below, $\Lambda_3=\Lambda\cup\{0\}$, with $\Lambda$ as in Section~\ref{sec:lower}.

The identity of Section~\ref{sec:lower} expresses $W_0$ through least elements of residue classes, which are hard to locate in general. At depth four with first-level profile, the elements of $S$ below $c+m$ are sums of at most four left primitive elements, so $n$ and $|D_4|$ can be read off from the sumsets of $X$ directly. The resulting formula serves two purposes: it shows that the restriction to the upper half in Theorem~\ref{thm:intro-uh} cannot simply be dropped, and it proves that it can be dropped when there are at most four left primitive elements.

\begin{proposition}\label{prop:closed}
With this notation,
\[
n=x+2+\bigl|B\cup(m+\Lambda_3)\bigr|,\qquad A=m-|D'|,\qquad
W_0(S)=(x+1)\,n+4A-c .
\]
\end{proposition}

\begin{proof}
The formula for $W_0$ is just the definition, $W_0=|P\cap L|\,n-4|D_4|+\rho$ with $\rho=4m-c$, rewritten using $|P\cap L|=x+1$ and $|D_4|=m-A$ (Proposition~\ref{prop:W0}). It holds for every numerical semigroup of depth four.

For $n$, sort the elements of $T$ by the number $k$ of generators used. Each has the form $km+y$ with $y\in jX$ for some $j\le k$, and $jX\subseteq[j,j\delta)$ for $j\ge1$, because $X\subseteq[1,\delta)$ and $\delta\le m$. With $k\le1$ we get $0$ and $m+(\{0\}\cup X)\subseteq[m,2m)$, which are $x+2$ elements of $L$. With $k=2$ we get $2m+B$, all below $2m+2\delta\le c$. With $k=3$ we get the elements $3m+y$ with $y\in\{0\}\cup X\cup2X\cup3X$, and those below $c$ are $3m+\Lambda_3$; in particular $\Lambda_3=\Lambda\cup\{0\}$. With $k\ge4$ nothing lies below $c$. The elements with $2\le k\le3$ make up $2m+\bigl(B\cup(m+\Lambda_3)\bigr)\subseteq[2m,c)$, which is disjoint from the first group. The formula for $n$ follows.

For $A$ we first observe that $D_4=T\cap[c,c+m)$. A sum of two elements of $S^*$ below $c+m$ has both summands below $c$, so it lies in $T$; conversely, an element of $T$ in $[c,c+m)$ exceeds every left primitive element and is therefore a sum of at least two generators. Write it as $km+y$, so that $c\le km+y<4m+\delta$. The case $k=2$ is impossible, since it would need $y\ge m+\delta$, whereas $y<2\delta\le m+\delta$. For $k=3$ the condition is $y\in[\delta,m+\delta)$, which forces $y\in2X\cup3X$. For $k=4$ it is $y<\delta$, that is, $y\in\Lambda_4$. And $k\ge5$ gives $km\ge c+m$. After subtracting $3m$, these are exactly the elements of $D'$.
\end{proof}

The sets $B$ and $m+\Lambda_3$ need not be disjoint: an element of $2X$ of the form $m+y$ with $y\in\Lambda_3$ lies in both. Thus $W_0$ depends only on the coincidences among sums of at most four elements of $X$ and their translates by $m$, and on the positions of these sums relative to $\delta$ and $m+\delta$. The following example shows that $W_0$ can be negative when a left primitive element lies in the lower half.

\begin{example}\label{ex:lowerneg}
Let $S=\langle66,98,101,108,109\rangle_{264}$. Here $m=\delta=66$, $c=4m=264$ and $X=\{32,35,42,43\}$, and $S$ is a numerical semigroup with conductor $264$. Indeed $263=3m+65$, and an element $km+y$ of $T$ with $y\in jX$, $j\le k$, equals $263$ only if $k=3$ and $y=65$, or $k\le 2$ and $y\ge 131$; but $65\notin\{0\}\cup X\cup2X$, $3X\subseteq[96,\infty)$ and $2X\subseteq[64,86]$. The left primitive element $98=m+32$ lies in the lower half, since $32<\delta/2=33$; it also lies below the range $[(3m+1)/2,(5m-1)/3]$ of the families of Eliahou and Fromentin.

One has
\[
2X=\{64,67,70,74,75,77,78,84,85,86\},
\]
so $|B|=15$, and $\Lambda_3=\Lambda_4=\{0,32,35,42,43,64\}$; the sets $B$ and $m+\Lambda_3$ are disjoint, so $n=6+21=27$. Next, $2X\cap[66,132)$ has $9$ elements, the $20$ formal $3$-sums have distinct values, which lie in $[96,129]$, and $m+\Lambda_4=\{66,98,101,108,109,130\}$ meets $2X\cup3X$ only in $109=32+35+42$. Hence $|D'|=9+20+6-1=34$, $A=32$ and
\[
W_0(S)=5\cdot27+4\cdot32-264=-1 .
\]
Wilf's inequality holds strictly: $e=5+32=37$ and $W(S)=37\cdot27-264=735$. The genus is $c-n=237$. Bacher's list \cite[Fig.~6]{Bac26} (version~11, 3 December 2026) contains a smaller semigroup of the same kind, $\langle58,84,91,95,96\rangle_{232}$, with $m=\delta=58$, $X=\{26,33,37,38\}$, $26<\delta/2$ and $W_0=-1$.
\end{example}

At least five left primitive elements are necessary for such an example.

\begin{theorem}\label{thm:fourlpe}
Let $S$ be a numerical semigroup of depth four with $c=3m+\delta$, first-level profile and at most four left primitive elements. If some left primitive element lies in $(m,m+\delta/2)$, then $W_0(S)\ge0$.
\end{theorem}

\begin{proof}
Theorem~\ref{thm:oneupper} covers the case $x\le2$, and more generally every case with at most one element of $X$ in $[\delta/2,\delta)$. What remains is $X=\{a,b,b'\}$ with $a<\delta/2\le b<b'<\delta$. With $x=3$ and $|D_4|=|D'|$, Proposition~\ref{prop:closed} reads
\[
W_0(S)=4n+4(m-|D'|)-(3m+\delta)=4\bigl(n-|D'|\bigr)+(m-\delta),
\]
so it suffices to show $|D'|\le n$.

We compare the two sets piece by piece. Put $B_-=B\cap[0,\delta)$, $B_+=B\cap[\delta,\infty)$, $E_3=\bigl(3X\cap[\delta,m+\delta)\bigr)\setminus\bigl(2X\cup(m+\Lambda_3)\bigr)$ and $E_4=\bigl(4X\cap[0,\delta)\bigr)\setminus\Lambda_3$. Since $\{0\}\cup X\subseteq[0,\delta)$ and $2X\subseteq[0,2\delta)\subseteq[0,m+\delta)$, we have $B_+=2X\cap[\delta,m+\delta)$. As $\Lambda_4=\Lambda_3\cup E_4$, the definition of $D'$ gives
\[
D'\subseteq\bigl(B_+\cup(m+\Lambda_3)\bigr)\cup E_3\cup(m+E_4).
\]
On the side of $n$, the set $B_-$ is disjoint from $B_+\cup(m+\Lambda_3)\subseteq[\delta,\infty)$, and Proposition~\ref{prop:closed} gives $n=5+|B_-|+\bigl|B_+\cup(m+\Lambda_3)\bigr|$. Subtracting,
\[
n-|D'|\ \ge\ 5+|B_-|-|E_3|-|E_4| ,
\]
and it remains to show $|E_3|+|E_4|\le5+|B_-|$.

Both $E_3$ and $E_4$ are controlled by the ten formal $3$-sums. An element of $E_3$ is the value of a formal $3$-sum of value at least $\delta$. An element of $E_4$ is the value of a formal $4$-sum of value below $\delta$; such a sum contains at most one of $b,b'$, as $b+b\ge\delta$, so it is $aaaa$, $aaab$ or $aaab'$. Deleting one $a$ leaves $aaa$, $aab$ or $aab'$, a formal $3$-sum of value below $\delta$, which therefore contributes nothing to $E_3$. The two kinds of contributions thus use different formal $3$-sums, and
\[
|E_3|+|E_4|\ \le\ 10 .
\]
It remains to bound $B_-$ from below. It contains $0$, $a$, $b$, $b'$ and, since $2a<\delta$, also $2a$.

When $2a\notin X$ these five elements are distinct, $|B_-|\ge5$, and $|E_3|+|E_4|\le10\le5+|B_-|$.

When $2a\in X$, necessarily $2a\in\{b,b'\}$, so $2a\ge\delta/2$. Every formal $4$-sum then has value at least $4a\ge\delta$, and $E_4$ is empty. The sum $aaa$ does not contribute to $E_3$ either, for $3a$ is below $\delta$ or equal to $a+2a\in2X$. So $|E_3|+|E_4|\le9$, while $|B_-|\ge4$.

Either way $|D'|\le n$, and $W_0(S)\ge m-\delta\ge0$.
\end{proof}

The argument yields $W_0(S)\ge\rho$. The bound is attained: $S=\langle42,61,66,69\rangle_{168}$, with $m=\delta=42$ and $X=\{19,24,27\}$, has $W_0(S)=0$. With four elements of $X$ the counting argument fails: in Example~\ref{ex:lowerneg} there are $20$ formal $3$-sums, and $|D'|=34>27=n$. Wilf's inequality itself is known in the range of Theorem~\ref{thm:fourlpe} by Svoray's four-generator theorem \cite{Svo26}; the new information concerns $W_0$.

\section{Open problems}\label{sec:problems}

The slot method settles the first level at depth four except in one configuration. We describe it, explain where the method runs out, and state inequalities that would settle the first level and, more generally, depth four.

\subsection*{The whole first level at depth four}
For depth-four semigroups with first-level profile, Corollary~\ref{cor:halves}, Remark~\ref{rem:lower} and Svoray's theorem \cite{Svo26} leave Wilf's inequality open only in one case. In it $x\ge4$, and at least one left primitive element lies in the lower half. Either at least three lie in the upper half, or exactly two do, say $m+\beta_1<m+\beta_2$, with $2\beta_2\ge m$ and at least ten elements $a\in X$ satisfying $m-\beta_1<a<\min\{\delta/4,m+\delta-2\beta_2\}$. The second alternative forces $x\ge12$, $\beta_1>m-\delta/4$ and $2\beta_2<\beta_1+\delta$. There $W_0$ can be negative (Example~\ref{ex:lowerneg} and the example of Bacher quoted in it).

The proof of Theorem~\ref{thm:oneupper} fails only at a slot conflict. With upper-half elements $\beta_1<\beta_2$, a lower summand $a$ may occur in the three active forms $a+2\beta_1$, $a+\beta_1+\beta_2$ and $a+2\beta_2$, against only two slots $(\beta_1,3m+a)$ and $(\beta_2,3m+a)$. Theorem~\ref{thm:twoupper} resolves this conflict with auxiliary slots, which no longer suffice only when many lower summands $a$ satisfy $4a<\delta\le m<a+\beta_1$ and $a+2\beta_2<m+\delta$. When three upper-half elements occur, the number of wraps can exceed the number of available slots: in Example~\ref{ex:lowerneg}, $\mathcal V_{\mathrm{all}}=24<\Omega=28$.

The first-level case would follow from the next inequality.

\begin{conjecture}\label{conj:first}
Every numerical semigroup of depth four with first-level profile satisfies
\[
\Omega\ \le\ \mathcal V_{\mathrm{all}}+A ,
\]
with $\Omega$ defined by least-offset representations.
\end{conjecture}

By Lemma~\ref{lem:fl-identity} it would give $W_0(S)+A\ge A_{\mathrm{hi}}\ge0$, hence $W(S)\ge A\,(n-5)\ge0$, since $n\ge5$ when $X\ne\emptyset$. It holds in Example~\ref{ex:lowerneg}, where $A=32$. With at most one left primitive element in the upper half, the proof of Theorem~\ref{thm:oneupper} even gives $\Omega\le\mathcal V_{\mathrm{all}}$. In general the term $A$ is needed: for $\langle14,22,23\rangle_{56}$, where $m=\delta=14$ and $X=\{8,9\}$, the counts are $\Omega=7$, $\mathcal V_{\mathrm{all}}=6$ and $A=4$. With $\mathcal V$ in place of $\mathcal V_{\mathrm{all}}$ the inequality can fail: for $m=19$, $\delta=18$ and $X=\{9,11,12\}$, all in the upper half, $\Omega=12$, $\mathcal V=9$, $A=2$ and $\mathcal V_{\mathrm{all}}=12$. The inequality $\Omega\le\mathcal V+A$ can also be attained: for $\langle7,9,11\rangle_{27}$ of Example~\ref{ex:slots}, one has $\Omega=\mathcal V=3$ and $A=0$.

The slots $(g,3m)$ with $4g\ge\delta$ and $(g,3m+y)$ with $y<g$ in $X$ are never used by the standard assignment. There are at most $x(x+1)/2$ of them. Exceptional wraps, on the other hand, have offsets that are values of formal $3$-sums, so a priori there can be of the order of $x^3$ of them.
A proof of Conjecture~\ref{conj:first} is therefore likely to need slots of value at least $c+m$ beyond these, or the closed formula of Proposition~\ref{prop:closed}.

\subsection*{Depth four in general}
Every numerical semigroup of depth four satisfies $W(S)=W_0(S)+A\,(n-4)$ by Proposition~\ref{prop:W0}. Since Wilf's inequality is known for $n\le4$ \cite{DM06}, the following would imply Wilf's conjecture at depth four.

\begin{conjecture}\label{conj:d4}
Every numerical semigroup of depth four satisfies $W_0(S)+A\ge0$.
\end{conjecture}

Theorem~\ref{thm:upperhalf} proves it when the left primitive elements other than $m$ lie in $[m+\delta/2,m+\delta)$. On the classes of Theorems~\ref{thm:lower}, \ref{thm:nonwrap}, \ref{thm:oneupper}, \ref{thm:twoupper} and~\ref{thm:fourlpe} it holds even without $A$. Outside first-level profiles Lemma~\ref{lem:fl-identity} does not apply, because its proof uses that every left primitive element has level one.

\end{document}